\documentclass[11pt,a4paper,reqno]{amsart}
\usepackage{amssymb,amsmath,amsthm}
\usepackage[T1]{fontenc}
\usepackage{enumerate}
\usepackage[all]{xy}
\usepackage{fullpage}
\usepackage{comment}
\usepackage{array}
\usepackage{longtable}
\usepackage{stmaryrd}
\usepackage{mathrsfs} 
\usepackage{xcolor}
\usepackage{mathtools}

\usepackage{inputenc}
\usepackage{todonotes}

\def\deg{\mathrm{deg}}

\def\dim{\mathrm{dim}}

\def\width{\operatorname{width}}

\usepackage{hyperref}
\hypersetup{
    colorlinks=true,
    linkcolor=blue,
    filecolor=red,  
    citecolor=green,
    urlcolor=cyan,
    pdftitle={Covering Minima Function Fields},
    pdfpagemode=FullScreen,
    }

\usepackage{cleveref}
\crefformat{section}{\S#2#1#3}
\crefformat{subsection}{\S#2#1#3}
\crefformat{subsubsection}{\S#2#1#3}
\usepackage{enumitem}
\usepackage{tikz}
\usepackage{mathdots}

\newtheorem{theorem}{Theorem}[section]
\newtheorem{lemma}[theorem]{Lemma}

\theoremstyle{definition}
\newtheorem{definition}[theorem]{Definition}

\theoremstyle{remark}
\newtheorem{remark}[theorem]{Remark}

\makeatletter
\newcommand{\subalign}[1]{%
  \vcenter{%
    \Let@ \restore@math@cr \default@tag
    \baselineskip\fontdimen10 \scriptfont\tw@
    \advance\baselineskip\fontdimen12 \scriptfont\tw@
    \lineskip\thr@@\fontdimen8 \scriptfont\thr@@
    \lineskiplimit\lineskip
    \ialign{\hfil$\m@th\scriptstyle##$&$\m@th\scriptstyle{}##$\hfil\crcr
      #1\crcr
    }%
  }%
}
\makeatother

\numberwithin{equation}{section}

\begin{document}
\title{Degeneracy of Certain Functionals in the Geometry of Numbers over Function Fields}
\author{Noy Soffer Aranov}
\address{Institute of Analysis and Number Theory\\
Graz University of Technology\\ Kopernikusgasse 24/II, 8010 Graz, Austria}
\email{noy.sofferaranov@tugraz.at}
\author{Katarina Krivoku\'{c}a}
\address{AG Diskrete Geometrie und Topologische Kombinatorik, Freie Universit\"at Berlin, Arnimallee 2, 14195 Berlin, Germany}
\email{katarina.krivokuca@fu-berlin.de}
\subjclass[2020]{Primary 11H06, 11H31; Secondary 52C07, 52C17, 11J61}
\keywords{Covering Minima, Packing Minima, Lattice Width, Geometry of Numbers, Function Fields, Gram Schmidt Algorithm for Subspaces}
\thanks{K.\ Krivoku\' ca is funded by the Deutsche Forschungsgemeinschaft (DFG, German Research Foundation) under Germany´s Excellence Strategy– The Berlin Mathematics Research Center MATH+ (EXC-2046/2, project ID: 390685689). N. Soffer Aranov is funded by a NAWI-Graz Starting grant.}
\begin{abstract}
    Covering minima, packing minima, and lattice width are functionals on the family of convex bodies, depending on lattices, which are closely related to covering and packing radii in subspaces in the classical setting. We prove that in the function field setting, these objects are degenerate and are closely related to the successive minima. The degeneracy of covering minima in this setting provides a flatness constant only depending on the characteristic of the underlying field. Our methods incorporate a modified Gram Schmidt algorithm to find an orthogonal basis for a subspace in an ultrametric space, as well as results by the first named author about reduction theory and covering radii in function fields. 
\end{abstract}

\maketitle

For a convex body $K\subseteq \mathbb{R}^n$ and a lattice $\Lambda\subseteq \mathbb{R}^n$, the \emph{covering radius} of $K$ with respect to $\Lambda$ is 
\[\mu(K,\Lambda)=\min\{\lambda>0:\lambda K+\Lambda=\mathbb{R}^n\}.\]
Equivalently, this is the largest scaling of the convex body $K$ which admits a $\Lambda$-free translate.\\
The \emph{lattice width} of $K$ with respect to $\Lambda$ is 
\[\width_\Lambda(K)=\inf_{f\in \Lambda^*\setminus\{0\}}\sup_{\mathbf{u},\mathbf{v}\in K}\vert f(\mathbf{u}-\mathbf{v})\vert.\]

A classical result in Geometry of Numbers is the \emph{Flatness theorem} due to Khinchin \cite{Khinchin}, stating that for a fixed dimension $n$, there exists a constant $Flt(n)$ such that every lattice-free convex body in $\mathbb{R}^n$ has lattice width at most $Flt(n)$. Explicitly,
\[Flt(n)=\sup\{\width_\Lambda(K)\;:\; \Lambda\subseteq \mathbb R^n \text{ lattice, }K\subseteq \mathbb R^n\text{ convex body, } K\cap \Lambda=\emptyset\}.\]
The existence of such a constant was used in Lenstra's landmark result \cite{Lenstra} to prove that integer linear programming with a fixed number of variables can be solved in polynomial time. The exact value of the flatness constant is only known in dimension $2$ due to Hurkens \cite{Hurkens}, see also \cite{latticereduced}, and the best know asymptotic upper bound is $O(n\sqrt{\log n})$ due to Letwin, Reis and Rothvoss \cite{LRR}. On the other hand, the trivial lower bound coming from the example of the standard unimodular simplex is $Flt(n)\geq n$.

In their seminal paper \cite{KL}, Kannan and Lov\'asz introduce the \emph{covering minima} of a convex body $K\subseteq \mathbb{R}^n$ with respect to a lattice $\Lambda\subseteq \mathbb{R}^n$ as 
\[\mu_i(K,\Lambda)=\min\{\lambda>0: (\lambda K+\Lambda)\cap V\neq 0, \text{ for every }n-i\text{ dimensional affine subspace }V\},\]
for every $1\leq i\leq n$. This sequence of functionals is constructed so that it interpolates between the reciprocal of the lattice width, as they show that $\mu_1(K,\Lambda)=\frac{1}{\operatorname{width}_\Lambda}(K)$, and the covering radius of a convex body, as $\mu_n(K,\Lambda)=\mu(K,\Lambda)$. One of the purposes of the introduction of covering minima was to give inequalities that hold between them, which further imply a polynomial upper bound on the flatness constant.\\
Similar functionals have been defined since, such as the \emph{packing minima} \cite{HSX,HHX} defined as the packing counterpart to covering minima, interpolating between successive minima of $K$ and successive minima of its polar body.\\

    In this paper, we continue the study of geometry of numbers over a function field, expanding on the previous work of the first named author \cite{ACovRad} on covering radii. We define function field analogues of the covering minima, lattice width and packing minima, and show that in this setting they all reduce to successive minima. Moreover, in contrast to the real setting, all of the covering minima collapse into the same value -- therefore the question of covering with respect to all affine subspaces of a fixed dimension always reduces to covering the whole ambient space. Similarly, all packing minima of a convex body with respect to a lattice will have the same value. Finally, we will describe lattice width in this setting and connect it with the results on covering minima, which shows that the flatness constant exists and is independent of the dimension.

\section{Introduction}
\subsection{Function Field Setting}
Let $q$ be a prime power, and let $\mathcal{R}=\mathbb{F}_q[x]$, whose field of fractions is given by $\mathcal{K}=\mathbb{F}_q(x)$. We equip $\mathcal{K}$ with an absolute value $\left|\frac{f}{g}\right|=q^{\deg(f)-\deg(g)}$, so that its completion with respect to $\vert \cdot \vert$ is the field of Laurent series over $\mathbb{F}_q$, which is given by
$$\mathcal{K}_{\infty}=\left\{\sum_{k=-\infty}^na_kx^k:n\in \mathbb{Z},a_k\in \mathbb{F}_q\right\}.$$
The unit ball in $\mathcal{K}_{\infty}$ is given by 
$$\mathcal{O}=\left\{\sum_{k=0}^{\infty}a_kx^{-k}:a_k\in \mathbb{F}_q\right\}=\left\{\alpha\in \mathcal{K}_{\infty}:\vert \alpha\vert\leq 1\right\}.$$
We define the measure on $\mathcal{K}_{\infty}$ to be the unique translation invariant measure $m$ satisfying $m(\mathcal{O})=1$. For $n\geq 1$, we denote the volume measure by $\operatorname{Vol}$, which is simply the product measure $\operatorname{Vol}(B_1\times\cdots\times B_n)=m(B_1)\cdots m(B_n)$, for sets $B_1,\dots,B_n\subseteq \mathcal{K}_{\infty}$. The absolute value lifts to a norm on $\mathcal{K}_{\infty}^n$, for any $n\geq 1$ by $\Vert \mathbf{v}\Vert=\max_{i=1,\dots,n}\vert v_i\vert$, where $\mathbf{v}=(v_1,\dots,v_n)$. This norm satisfies the \emph{ultrametric inequality}.
\begin{lemma}[Ultrametric inequality]\label{lem:UM}
    For any $\mathbf{u},\mathbf{v}\in \mathcal{K}_{\infty}^n$, we have $\Vert \mathbf{u}+\mathbf{v}\Vert\leq \max\{\Vert \mathbf{u}\Vert,\Vert \mathbf{v}\Vert\}$.
\end{lemma}
Using the ultrametric inequality (Lemma \ref{lem:UM}), one can define orthogonality of vectors (see for example \cite{Mahler,RW,KST,ACovRad}).
\begin{definition}
    We say that a set of vectors $\mathbf{v}_1,\dots,\mathbf{v}_k\in \mathcal{K}_{\infty}^n$ are orthogonal if for every $\alpha_1,\dots,\alpha_k\in \mathcal{K}_{\infty}$, we have 
    $$\Vert \alpha_1\mathbf{v}_1+\dots+\alpha_k\mathbf{v}_k\Vert=\max_{i=1,\dots,k}\vert \alpha_i\vert\cdot \Vert \mathbf{v}_i\Vert.$$
\end{definition}
A convex body in this setting is defined to be a linear image of the unit ball, that is $\mathcal{C}=h\mathcal{O}^n$, where $h\in \operatorname{GL}_n(\mathcal{K}_{\infty})$. Mahler \cite{Mahler} proved that these are the only sets $X\subseteq \mathcal{K}_{\infty}^n$ satisfying the following property, which is the natural analogue of convexity: for any $\mathbf{u},\mathbf{v}\in X$ and for any $\alpha,\beta\in \mathcal{O}$, we have $\alpha\mathbf{u}+\beta\mathbf{v}\in X$. 

In this setting, lattices are of the form $\Lambda=g\mathcal{R}^n$, where $g\in \operatorname{GL}_n(\mathcal{K}_{\infty})$ is some invertible matrix. For a lattice $\Lambda=g\mathcal{R}^n$, we define its determinant by $\det(\Lambda)=\vert \det(g)\vert$. Using this definition, Mahler \cite{Mahler} proved in his seminal paper a version of Minkowski's 2nd theorem, which implies that the successive minima are orthogonal to each other. See also \cite[Lemma 5.1]{ABCount} for a modern proof. 
\begin{theorem}[Equations (24) and (25) in \cite{Mahler}]\label{thm:Mink2nd}
    Let $\Lambda\subseteq \mathcal{K}_{\infty}^n$ be a lattice and $\mathcal{C}\subseteq \mathcal{K}_\infty^n$ a convex body. For $i=1,\dots,n$, define the $i$-th successive minima of $\mathcal C$ with respect to $\Lambda$ by
    $$\lambda_{i}(\Lambda,\mathcal{C})=\min\left\{r>0:\Lambda\cap x^{\log_qr}\mathcal{C}^n\text{ contains }i\text{ linearly independent vectors}\right\}.$$
    Then
    $$\prod_{i=1}^n\lambda_i(\Lambda,\mathcal{C})=\frac{\det(\Lambda)}{\operatorname{Vol}(\mathcal{C})}.$$
\end{theorem}
Moreover, the first named author proved that an orthogonal $\mathcal{R}$ basis of a lattice must be a basis of vectors realizing the successive minima of the lattice, that is, successive minima of the unit ball with respect to the lattice \cite[Theorem 1.21]{ACovRad} (see also \cite[Lemma 5.1]{ABCount} for a version for sublattices). Given a lattice $\Lambda$, we define the \emph{dual lattice} $\Lambda^*$ as the set of linear functionals $f:\mathcal{K}_{\infty}^n\rightarrow \mathcal{K}$ such that $f(\Lambda)\subseteq \mathcal{R}$.

For a lattice $\Lambda\subseteq \mathcal{K}_{\infty}^n$ and a convex body $\mathcal{C}$, define the $i$-th covering minima of $\Lambda$ by 
$$\mu_i(\Lambda,\mathcal{C})=\min\left\{r>0:(x^{\log_qr}\mathcal{C}+\Lambda)\cap V\neq \emptyset, \text{ for every }n-i\text{ dimensional affine subspace }V\right\}.$$
We note that $\mu_n(\Lambda,\mathcal{C})$ coincides with the definition of $\operatorname{CovRad}_{\mathcal{C}}(\Lambda)$ as in \cite{ACovRad} and that the sequence $\{\mu_i(\Lambda,\mathcal{C})\}_{i=1}^n$ is increasing in $i$. Moreover, the first named author \cite{ACovRad} computed the covering radius of a covering body with respect to a lattice in terms of its successive minima.
\begin{theorem}{\cite[Theorem 1.25]{ACovRad}}\label{thm:Covrad}
    Let $\Lambda\subseteq \mathcal{K}_{\infty}^n$ be a lattice. Then $\operatorname{CovRad}_{\mathcal{C}}(\Lambda)=\frac{1}{q}\lambda_n(\Lambda,\mathcal{C})$.
\end{theorem}
\subsection{Main Results}
We first use Theorem \ref{thm:Covrad} and a modified Gram Schmidt algorithm to compute the covering minima of every lattice. 
\begin{theorem}\label{thm:CovMin}
    For every lattice $\Lambda\subseteq \mathcal{K}_{\infty}^n$, and for every $i=1,\dots,n$, we have 
    $$\mu_i(\Lambda,\mathcal{C})=\frac{1}{q}\lambda_n(\Lambda,\mathcal{C})=\operatorname{CovRad}_{\mathcal{C}}(\Lambda).$$
\end{theorem}
The lattice width is a quantity strongly related to the covering minima, which is defined for a convex body $\mathcal{C}\subseteq\mathcal{K}_{\infty}^n$ and a lattice $\Lambda$ by 
$$\width_{\Lambda}(\mathcal{C})=\inf_{f\in \Lambda^*\setminus\{0\}}\sup_{\mathbf{u},\mathbf{v}\in \mathcal{C}}\vert f(\mathbf{u}-\mathbf{v})\vert.$$

\begin{theorem}\label{thm:Width}
    For every lattice $\Lambda$, we have $\operatorname{width}_{\Lambda}(\mathcal{C})=\frac{1}{\lambda_n(\Lambda,\mathcal{C})}.$
\end{theorem}

The following result is the function field analogue of the Flatness theorem \cite{Khinchin,KL,latticereduced}, which gives a constant upper bound on the lattice width of a convex body that can be translated into a lattice-free position. In the classical setting, the explicit constants are dimension dependent and unknown in dimensions higher than $2$, whereas in the function field setting, we obtain a global constant depending only on the characteristic of the underlying field.
\begin{theorem}\label{thm:flatness}
    Let $\Lambda\subseteq \mathcal{K}_\infty^n$ be a lattice and $\mathcal{C}\subseteq \mathcal{K}_{\infty}^n$ be a convex body. Then there exists $\mathbf{v}\in \mathcal{K}_{\infty}^n$, such that $(\mathbf{v}+\mathcal{C})\cap \Lambda=\emptyset$ if and only if $\operatorname{width}_\Lambda(\mathcal C)\leq \frac{1}{q^2}.$
\end{theorem}

In this setting, one can also define the packing minima, which were defined in the real setting by Henk, Schymura, and Xue \cite{HSX}. For a lattice $\Lambda\subseteq \mathcal{K}_{\infty}^n$, a convex body $\mathcal{C}\subseteq \mathcal{K}_{\infty}^n$, and $i=1,\dots,n$, define the $i$-th covering minima of $\mathcal{C}$ with respect to $\Lambda$ as
$$\rho_i(\Lambda, \mathcal{C})=\inf\left\{\rho>0:\left(x^{\log_q\rho}\mathcal{C}+L\right)\cap \Lambda\neq L\cap \Lambda,\,\,\,\forall L\in \mathcal{G}(\mathcal{K}_{\infty}^n,n-i)\right\},$$
where $\mathcal{G}(\mathcal{K}_{\infty}^n,n-i)$ is the space of all linear $n-i$ dimensional subspaces contained in $\mathcal{K}_{\infty}^n$.
\begin{theorem}\label{prop:PackMin}
    For every $i=1,\dots,n$, we have $\rho_{i}(\Lambda,\mathcal{C})=\lambda_1(\Lambda, \mathcal{C})$.
\end{theorem}
A consequence of Theorem \ref{thm:CovMin} and Theorem \ref{prop:PackMin} is that the packing and covering cannot be improved when restricting to a lower dimensional subspace, whereas in the real setting, this is untrue. For examples of convex bodies having all covering minima distinct, see \cite{CSS,ubcm,MS},  and for that of packing minima, see \cite{HHX}.
\subsection*{Organization of the Paper}
In section \cref{sec:GS}, we develop a modified Gram Schmidt orthogonalization algorithm for subspaces, which is then used in \cref{sec:CovMin} to prove Theorem \ref{thm:CovMin}. Theorems \ref{thm:Width}, \ref{thm:flatness}, and \ref{prop:PackMin} are proved in sections \cref{sec:LattWid}, \cref{sec:Flat}, and \cref{sec:Pack} respectively.
\subsection*{Acknowledgements}
We would like to thank the organizers of the Quadratic Lattices in Prague Conference, Vita Kala, Daejun Kim, and Pavlo Yatsyna, who invited us both to give a talk, which gave rise to this paper. We also thank Ansgar Freyer for helpful comments.
\subsection*{Declaration of AI Usage}
We did not use any form of AI throughout the production of this paper. All of the ideas and writing are entirely our own, and we take full responsibility for them. 
\section{A Gram Schmidt Algorithm for Subspaces}\label{sec:GS}
Kleinbock, Shi, and Tomanov \cite[Lemma 3.3]{KST} introduced an algorithm to orthogonalize vectors in $\mathcal{K}_{\infty}$. To compute the covering minima in this setting, we modify their algorithm to create a convenient representation of an affine subspace.

Let $V\subseteq \mathcal{K}_{\infty}^n$ be an $i$ dimensional linear subspace, let $\mathbf{u}\in \mathcal{K}_{\infty}^n$ be a vector, and let $\mathcal{B}=\{\mathbf{b}^{(1)},\dots,\mathbf{b}^{(n)}\}$ be an orthogonal basis for $\mathcal{K}_\infty^n$. We create a new representation of the affine subspace $V+\mathbf{u}$ along the basis $\mathcal{B}$. For these purposes, assume that $V=\operatorname{span}_{\mathcal{K}_{\infty}}\{\mathbf{v}^{(1)},\dots,\mathbf{v}^{(i)}\}$, where $\Vert \mathbf{v}^{(j)}\Vert=1$ for every $j=1,\dots,i$. Let $\mathbf{u}=\sum_{j=1}^nu_j\mathbf{b}^{(j)}$ and let $\mathbf{v}^{(\ell)}=\sum_{j=1}^nv_{j,\ell}\mathbf{b}^{(j)}$. First, we orthogonalize the vectors $\mathbf{v}^{(\ell)}$.

We note that this stage is similar to the algorithm presented in \cite[Lemma 3.3]{KST}, but the difference here is that we orthogonalize along any orthogonal basis $\mathcal{B}$, whereas \cite[Lemma 3.3]{KST} uses the basis $\mathcal{B}=\{\mathbf{e}_1,\dots,\mathbf{e}_n\}$. This added flexibility enables us to orthogonalize along bases of successive minima of an arbitrary lattice. This can be viewed as a generalization of results of the first named author and Taehyeong Kim \cite[Section 4.2]{AK}, where an orthogonalization algorithm along successive minima of Farey lattices was introduced.
\begin{theorem}[Affine subspace orthogonalization]
\label{thm:GSAffSub}
    Let $V,\mathcal{B},\mathbf{u}$ be as above. Then there exists a subset $I\subseteq [n]$ with $\vert I\vert=i$, such that 
    \begin{enumerate}
        \item \label{eqn:Vform} $V=\operatorname{span}_{\mathcal{K}_\infty}\{\mathbf{b}^{(j)}+\mathbf{w}^{(j)}:j\in I\}$, where $\Vert \mathbf{w}^{(j)}\Vert\leq \Vert \mathbf{b}^{(j)}\Vert$ for every $j\in [I]$ and $\mathbf{w}^{(j)}\in \operatorname{span}_{\mathcal{K}}\{\mathbf{b}^{(\ell)}:\ell\in [n]\setminus I\}$;
        \item \label{eqn:uForm} $\mathbf{u}$ can be chosen so that $\mathbf{u}\in \operatorname{span}_{\mathcal{K}_{\infty}}\{\mathbf{b}^{(\ell)}:\ell\notin I\}$.
    \end{enumerate}
\end{theorem}
\begin{proof}
    Let $\mathbf{w}^{(1)}=\mathbf{v}^{(1)}$, Let $\ell_1\in [n]$ be an index satisfying $\Vert \mathbf{w}^{(1)}\Vert=\vert v_{\ell_1,1}\vert \Vert \mathbf{b}^{(\ell_1)}\Vert$. For every $j=2,\dots,i$, we replace $v^{(j)}$ with $\mathbf{w}^{(j)}:=\mathbf{v}^{(j)}-\frac{\mathbf{v}_{\ell_1,j}}{v_{\ell_1,1}}\mathbf{w}^{(1)}$, so that the coefficient of $\mathbf{b}^{(\ell_1)}$ of $\mathbf{w}^{(j)}$ is equal to zero. Moreover, by Lemma \ref{lem:UM}, $\Vert \mathbf{w}^{(j)}\Vert\leq \max\{\Vert \mathbf{v}^{(j)}\Vert,\Vert \mathbf{w}^{(1)}\Vert\}=1$. Now we continue this process. 

    Assume that for some $1\leq k\leq i$, we have generated in such a way vectors $$\mathbf{w}^{(1)}=\sum_{\ell=1}^nw_{\ell,1}\mathbf{b}^{(\ell)},\dots,\mathbf{w}^{(i)}=\sum_{\ell=1}^nw_{\ell,i}\mathbf{b}^{(\ell)}$$ which have an associated subset of $k$ distinct integers, $\{\ell_1,\dots,\ell_k\}\subseteq [n]$, for which 
    \begin{enumerate}
        \item \label{eq:l_s}for every $s=1,\dots,k$, we have $\Vert \mathbf{w}^{(s)}\Vert=\vert w_{\ell_s,s}\vert\cdot \Vert \mathbf{b}^{(\ell_s)}\Vert$;
        \item \label{eq:w_l_s,j=0}for every $s=1,\dots,k$ and for every $j=s+1,\dots,i$, we have $w_{\ell_s,j}=0$;
        \item \label{eq:w_j<1}$\Vert \mathbf{w}^{(j)}\Vert\leq 1$ for every $j=1,\dots,i$;
        \item \label{eq:spanSame}$\operatorname{span}_{\mathcal{K}_{\infty}}\{\mathbf{v}^{(1)},\dots,\mathbf{v}^{(k)}\}=\operatorname{span}_{\mathcal{K}_{\infty}}\{\mathbf{w}^{(1)},\dots,\mathbf{w}^{(k)}\}$.
    \end{enumerate}
    We now choose $\ell_{k+1}\in [n]\setminus \{\ell_1,\dots,\ell_k\}$ for which $\Vert \mathbf{w}^{(k+1)}\Vert=\vert w_{\ell_{k+1}}\vert\cdot\Vert \mathbf{b}^{(\ell_{k+1})}\Vert$. Note that since $w_{\ell_j,k+1}=0$ for every $j=1,\dots,k$, one can ensure that $\ell_{k+1}\notin \{\ell_1,\dots,\ell_k\}$. For every $j=k+2,\dots,i$, we now replace $\mathbf{w}^{(j)}$ with $\mathbf{w}^{(j)}-\frac{w_{\ell_{k+1},j}}{w_{\ell_{k+1},\ell_{k+1}}}\mathbf{w}^{(\ell_{k+1})}$, so that by Lemma \ref{lem:UM}, $$\left\Vert\mathbf{w}^{(j)}-\frac{w_{\ell_{k+1},j}}{w_{\ell_{k+1},\ell_{k+1}}}\mathbf{w}^{(\ell_{k+1})}\right\Vert\leq \max\left\{\Vert \mathbf{w}^{(j)}\Vert,\left|\frac{w_{\ell_{k+1},j}}{w_{\ell_{k+1},\ell_{k+1}}}\right|\Vert \mathbf{w}^{(\ell_{k+1})}\right\}\leq 1,$$ and also the coefficient of $\mathbf{b}^{(\ell_{k+1})}$ of the replaced vector is $0$. Thus, we obtain a set $\{\ell_1,\dots,\ell_{k+1}\}$ for which conditions \eqref{eq:l_s}, \eqref{eq:w_l_s,j=0}, \eqref{eq:w_j<1}, and \eqref{eq:spanSame} all hold when replacing $k$ with $k+1$.
    
    We continue with this process until we obtain a set of vectors $$\mathbf{w}^{(1)}=\sum_{\ell=1}^nw_{\ell,1}\mathbf{b}^{(\ell)},\dots,\mathbf{w}^{(i)}=\sum_{\ell=1}^iw_{\ell,i}\mathbf{b}^{(\ell)}$$ and a set of indices $\{\ell_1,\dots,\ell_i\}\subseteq [n]$ for which 
    \begin{enumerate}
        \item for every $s=1,\dots,i$, we have $\Vert \mathbf{w}^{(s)}\Vert=\vert w_{\ell_s,s}\vert\cdot \Vert \mathbf{b}^{(\ell_s)}\Vert$;
        \item $\Vert \mathbf{w}^{(j)}\Vert\leq 1$ for every $j=1,\dots,i$;
        \item for every $s=1,\dots,i$ and for every $j=s+1,\dots,i$ we have $w_{\ell_s,j}=0$;
        \item $V=\operatorname{span}_{\mathcal{K}_{\infty}}\{\mathbf{w}^{(1)},\dots,\mathbf{w}^{(i)}\}$.
    \end{enumerate}
    We now reverse this process by first setting $\mathbf{x}^{(i)}=\mathbf{w}^{(i)}$. For every $j=1,\dots,i$, we replace $\mathbf{w}^{(j)}$ with $\mathbf{x}^{(j)}=\mathbf{w}^{(j)}-\frac{w_{\ell_i,j}}{w_{\ell_i,i}}\mathbf{x}^{(i)}$. Then, the coefficient of $\mathbf{b}^{\ell_i}$ of $\mathbf{x}^{(j)}$ is zero and $\Vert \mathbf{x}^{(j)}\Vert\leq 1$. This process is continued for $k=i,i-1,\dots,1$, until we obtain a set of vectors $\mathbf{x}^{(1)}=\sum_{\ell=1}^n\alpha_{\ell,1}\mathbf{b}^{(\ell)},\dots,\mathbf{x}^{(i)}=\sum_{\ell=1}^n\alpha_{\ell,i}\mathbf{b}^{(\ell)}$, such that
    \begin{enumerate}
        \item for every $s=1,\dots,i$, we have $\Vert \mathbf{x}^{(s)}\Vert=\vert x_{\ell_s,s}\vert\cdot \Vert \mathbf{b}^{(\ell_s)}\Vert \leq 1$;
        \item for every $j,k=1,\dots,i$ with $j\neq k$, we have $\alpha_{\ell_j,k}=0$;
        \item $V=\operatorname{span}_{\mathcal{K}_{\infty}}\{\mathbf{x}^{(1)},\dots,\mathbf{x}^{(i)}\}$.
    \end{enumerate}
    Thus, by replacing $\mathbf{x}^{(j)}$ with $\frac{1}{\alpha_{\ell_j,j}}\mathbf{x}^{(j)}$, one can write $\mathbf{x}^{(j)}=\mathbf{b}^{(\ell_j)}+\mathbf{w}^{(j)}$, where $\Vert \mathbf{w}^{(j)}\Vert\leq \Vert \mathbf{b}^{(\ell_j)}\Vert$ and $\mathbf{w}^{(j)}\in \operatorname{span}\{\mathbf{b}^{(\ell)}:\ell\notin I\}$. Therefore, by letting $I=\{\ell_1,\dots,\ell_i\}$, we obtain that $V=\operatorname{span}\{\mathbf{b}^{(\ell_j)}+\mathbf{w}^{(j)}:\ell_j\in I\}$, which concludes the proof of \eqref{eqn:Vform}.

    As for \eqref{eqn:uForm}, we first note that the set $\mathcal{B}'=\{\mathbf{b}^{(\ell_j)}+\mathbf{w}^{(j)}:\ell_j\in I\}\cup\{\mathbf{b}^{(j)}:j\notin I\}$ is orthogonal, since $\mathcal{B}$ is orthogonal. Thus, $\mathcal{B}'$ is a basis for $\mathcal{K}_{\infty}^n$, so that there exist $c_1,\dots,c_n\in \mathcal{K}_{\infty}^n$, such that $\mathbf{u}=\sum_{j=1}^ic_j(\mathbf{b}^{(\ell_j)}+\mathbf{w}^{(j)})+\sum_{\ell\notin I}c_{\ell}\mathbf{b}^{(\ell)}$. Since $\sum_{j=1}^ic_j(\mathbf{b}^{(\ell_j)}+\mathbf{w}^{(j)})\in V$, we have $V+\mathbf{u}=V+\sum_{\ell\notin I}c_{\ell}\mathbf{b}^{(\ell)}$, so that $\mathbf{u}$ can be replaced with $\sum_{\ell\notin I}c_{\ell}\mathbf{b}^{(\ell)}$, which concludes the proof of \eqref{eqn:uForm}. 
\end{proof}
\begin{remark}
    The algorithm presented in the proof of Theorem \ref{thm:GSAffSub} is very similar to that of \cite[Lemma 3.3]{KST}. Despite this, there are two major differences. The first is that we enable orthogonalization along any orthogonal basis of $\mathcal{K}_{\infty}^n$, whereas in \cite[Lemma 3.3]{KST}, the only basis considered is the standard basis $\{\mathbf{e}_1,\dots,\mathbf{e}_n\}$. The second difference is that we orthogonalize backwards, after orthogonalizing forwards. This provides a simpler basis to work with. On the other hand, in \cite[Lemma 3.3]{KST}, it was important that at every stage $j=1,\dots,i$, it holds that $\operatorname{span}_{\mathcal{K}_{\infty}}\{\mathbf{v}^{(1)},\dots,\mathbf{v}^{(j)}\}=\operatorname{span}_{\mathcal{K}_{\infty}}\{\mathbf{w}^{(1)},\dots,\mathbf{w}^{(j)}\}$, whereas this is not important when finding an orthogonal basis for a subspace. 
\end{remark}
\section{A Computation of the Covering Minima}\label{sec:CovMin}
We first note that to compute $\mu_i(\Lambda,\mathcal{C})$, it suffices to consider only $\mathcal{C}=\mathcal{O}^n$.
\begin{lemma}\label{lem:convBod}
    Let $\mathcal{C}=h\mathcal{O}^n$ and let $\Lambda\subseteq \mathcal{K}_{\infty}^n$ be a lattice. Then for every $i=1,\dots,n$, we have $\mu_i(\Lambda,\mathcal{C})=\mu_i(h^{-1}\Lambda,\mathcal{O}^n)$.
\end{lemma}
\begin{proof}
Assume that $(x^{\log_qr}\mathcal{C}+\Lambda)\cap V\neq \emptyset$, for every affine $n-i$ dimensional subspace $V$. Then, $(x^{\log_q r}\mathcal{O}^n+h^{-1}\Lambda)\cap V\neq \emptyset$ for every $n-i$ dimensional subspace $V$, as $\operatorname{GL}_n(\mathcal{K}_{\infty})$ acts on the $n-i$ dimensional Grassmanian transitively. Hence, $\mu_i(\Lambda,\mathcal{C})=\mu_i(h^{-1}\Lambda,\mathcal{O}^n)$.  
\end{proof}
In view of this Lemma, we denote by $\mu_i(\Lambda)$ the corresponding covering minimum of the unit ball $\mathcal O^n$.

To prove Theorem \ref{thm:CovMin} and Theorem  \ref{prop:PackMin}, we need to use the following decomposition theorem from \cite{ACovRad}.
\begin{theorem}{\cite[Theorem 1.24]{ACovRad}}
\label{them:ughDec}
    Let $\Lambda\subseteq \mathcal{K}_{\infty}^n$ be a lattice. Then there exists $u\in \operatorname{SL}_n(\mathcal{O})$ such that $\Lambda=u\operatorname{diag}\left\{x^{\log_q\lambda_1(\Lambda)},\dots,x^{\log_q\lambda_n(\Lambda)}\right\}\mathcal{R}^n$.
\end{theorem}
We first remark that for every $i=1,\dots,n$, we have $\mu_i(\Lambda)\leq \mu_n(\Lambda)=\operatorname{CovRad}(\Lambda)$. By Theorem \ref{thm:Covrad}, to prove Theorem \ref{thm:CovMin}, it suffices to prove that $\mu_i(\Lambda)\geq \frac{1}{q}\lambda_n(\Lambda)=\operatorname{CovRad}(\Lambda)$.
\begin{lemma}
\label{lem:SL_n(O)inv}
    For every $i=1,\dots,n$, the $i$-th covering minima is invariant under $\operatorname{SL}_n(\mathcal{O})$. 
\end{lemma}
\begin{proof}
    Since $\mathcal{O}^n$ is $\operatorname{SL}_n(\mathcal{O})$ invariant, for every $u\in \operatorname{SL}_n(\mathcal{O})$, we have
    \begin{equation*}
    \begin{split}
        \mu_i(u\Lambda)=\min\left\{r>0:(x^{\log r}\mathcal{O}^n+u\Lambda)\cap V\neq \emptyset, \text{ for every affine }n-i\text{ dimensional subspace }V\right\}\\
        =\min\left\{r>0:(x^{\log r}\mathcal{O}^n+\Lambda)\cap u^{-1}V\neq \emptyset, \text{ for every affine }n-i\text{ dimensional subspace }V\right\}=\mu_i(\Lambda). 
    \end{split}
    \end{equation*}
\end{proof}
\begin{proof}[Proof of Theorem \ref{thm:CovMin}]
By Theorem \ref{them:ughDec} and Lemma \ref{lem:SL_n(O)inv}, it suffices to compute $\mu_i(\Lambda)$ for $$\Lambda=\operatorname{diag}\left\{x^{\log_q \lambda_1(\Lambda)}\mathbf{e}^{(1)},\dots ,x^{\log_q\lambda_n(\Lambda)}\mathbf{e}^{(n)}\right\}\mathcal{R}^n.$$ For brevity, denote $\lambda_j=\lambda_j(\Lambda)$.

We now apply Theorem \ref{thm:GSAffSub} along the basis $\mathcal{B}=\left\{x^{\log_q\lambda_1(\Lambda)}\mathbf{e}^{(1)},\dots,x^{\log_q\lambda_n(\Lambda)}\mathbf{e}^{(n)}\right\}$ for some affine subspace $V+\mathbf{u}$, where $\dim(V)=n-i$. By Theorem \ref{thm:GSAffSub}, there exists $I\subseteq [n]$ with $\vert I\vert=n-i$, such that $V=\operatorname{span}\{x^{\log \lambda_j}\mathbf{e}^{(j)}+\mathbf{w}^{(j)}:j\in I\}$, for some $\mathbf{w}^{(j)}\in \operatorname{span}\{\mathbf{e}_\ell:\ell\notin I\}$ with $\Vert \mathbf{w}^{(j)}\Vert\leq \lambda_j$, and we can choose $\mathbf{u}=\sum_{\ell\notin I}u_{\ell}x^{\log_q \lambda_{\ell}}\mathbf{e}_{\ell}$, where $u_{\ell}\in \mathcal{K}_{\infty}$. 

For a vector $\mathbf{v}\in \mathcal{K}_{\infty}^n$ of the form $\mathbf{v}=\sum_{j=1}^nv_jx^{\log_q \lambda_j}\mathbf{e}^{(j)}$, the vector of $\Lambda$ which is closest to $\mathbf{v}$ is the vector $[\mathbf{v}]_{\Lambda}:=\sum_{j=1}^n[v_j]x^{\log_q \lambda_j}\mathbf{e}^{(j)}$, and $$\Vert \mathbf{v}-[\mathbf{v}]_{\Lambda}\Vert=\left\Vert\sum_{j=1}^n\langle v_j\rangle x^{\log_q \lambda_j}\mathbf{e}^{(j)}\right\Vert=\max_{j=1,\dots,n}\vert \langle v_j\rangle\vert\cdot \lambda_j(\Lambda).$$ Using this fact, note that $(V+\mathbf{u})\cap (\Lambda+x^r\mathcal{O}^n)\neq \emptyset$ if and only if there exist $a_1,\dots,a_n\in \mathcal{R}$ and $\xi_1,\dots,\xi_{n-i}\in \mathcal{K}_{\infty}$, such that 
\begin{equation}
\label{eqn:CovMinDefExp}
    q^r\geq \left\Vert \sum_{j\in I}\xi_jx^{\log_q\lambda_j}(\mathbf{e}^{(j)}+\mathbf{w}^{(j)})+\sum_{\ell\notin I}u_{\ell}x^{\log_q\lambda_\ell}\mathbf{e}^{(\ell)}-\sum_{j=1}^na_jx^{\log_q\lambda_j}\mathbf{e}^{(j)}\right\Vert.
\end{equation}
For $j\in I$, write $\mathbf{w}^{(j)}=\sum_{\ell\notin I}w_{\ell,j}x^{\log_q\lambda_{\ell}}\mathbf{e}^{(\ell)}$, so that the right hand side of \eqref{eqn:CovMinDefExp} is greater than or equal to 
\begin{equation}
\begin{split}
\label{eqn:ExpCompInt}
    \left\Vert\sum_{j\in I}\langle \xi_j\rangle x^{\log_q\lambda_j}\mathbf{e}^{(j)}+\sum_{\ell\notin I}x^{\log_q\lambda_{\ell}}\mathbf{e}_{\ell}\left\langle u_{\ell}+\sum_{j\in I}x^{\log_q\lambda_j}\xi_jw_{\ell,j}\right\rangle\right\Vert\\
    =\max\left\{\max_{j\in I}\vert \langle \xi_j\rangle\vert \lambda_j(\Lambda),\max_{\ell\notin I}\lambda_{\ell}(\Lambda)\cdot \left|\left\langle u_{\ell}+\sum_{j\in I}x^{\log_q\lambda_j}\xi_jw_{\ell,j}\right\rangle\right|\right\}.
\end{split}
\end{equation}
Note that if $1\leq i\leq n-1$, $I\subseteq [n]$ is any subset with $\vert I\vert=n-i$ and $n\notin I$, $V=\operatorname{span}\{x^{\log_q\lambda_j}\mathbf{e}^{(j)}:j\in I\}$, and $\mathbf{u}=x^{\log_q\lambda_n-1}\mathbf{e}_n$, then the second line of \eqref{eqn:ExpCompInt} is equal to 
\begin{equation}
    \max\left\{\max_{j\in I}\vert \langle\xi_j\rangle\vert\cdot \lambda_j(\Lambda),\frac{1}{q}\lambda_n(\Lambda)\right\}=\frac{1}{q}\lambda_n(\Lambda).
\end{equation}
As a consequence, $\mu_i(\Lambda)\geq \frac{1}{q}\lambda_n(\Lambda)$. On the other hand, by Theorem \ref{thm:CovMin}, for every $i=1,\dots,n$, we have $\mu_i(\Lambda)\leq \frac{1}{q}\lambda_n(\Lambda)$, so that $\mu_i(\Lambda)=\frac{1}{q}\lambda_n(\Lambda)$. \end{proof}
\section{Lattice width}\label{sec:LattWid}
We first note that it suffices to assume that $\mathcal{C}=\mathcal{O}^n$.
\begin{lemma}\label{lem:widthConv}
    For every convex body $\mathcal{C}=h\mathcal{O}^n\subseteq \mathcal{K}_{\infty}^n$, where $h\in \operatorname{GL}_n(\mathcal{K}_{\infty})$ and $\Lambda\subseteq \mathcal{K}_{\infty}^n$, we have 
    $$\operatorname{width}_{\Lambda}(\mathcal{C})=\operatorname{width}_{h^{-1}\Lambda}(\mathcal{O}^n)=\inf_{f\in (h^{-1}\Lambda)^*}\sup_{\mathbf{v}\in \mathcal{O}^n}\vert f(\mathbf{v})\vert.$$
\end{lemma}
\begin{proof}
    By definition,
    \begin{equation}
    \begin{split}
        \operatorname{width}_{\Lambda}(h\mathcal{O}^n)=\inf_{f\in \Lambda^*\setminus\{0\}}\sup_{\mathbf{u},\mathbf{v}\in h\mathcal{O}^n}\vert f(\mathbf{v}-\mathbf{u})\vert=\inf_{f\in \Lambda^*\setminus\{0\}}\sup_{\mathbf{u},\mathbf{v}\in \mathcal{O}^n}\vert f(h\mathbf{u})-f(h\mathbf{v})\vert=\\
        =\inf_{f\in (h^{-1}\Lambda)^*}\sup_{\mathbf{u},\mathbf{v}\in \mathcal{O}^n}\vert f(\mathbf{u})-f(\mathbf{v})\vert=\width_{h^{-1}\Lambda}(\mathcal{O}^n).
    \end{split}
    \end{equation}
    On the other hand, since $\mathbf{0}\in \mathcal{O}^n$, the ultrametric inequality (Lemma \ref{lem:UM}) implies that the difference of two points in $\mathcal O ^n$ is in $\mathcal{O}^n$. Thus, for every $f\in (\mathcal{K}_\infty^n)^*$, we have 
$$\sup_{\mathbf{u},\mathbf{v}\in \mathcal{O}^n}\vert f(\mathbf{u})-f(\mathbf{v})\vert=\sup_{\mathbf{v}\in \mathcal{O}^n}\vert f(\mathbf{v})\vert.$$
\end{proof}
Lemma \ref{lem:widthConv} motivates the notation $\width(\Lambda):=\width_{\Lambda}(\mathcal{O}^n)$.
\begin{proof}[Proof of Theorem \ref{thm:Width}]
    By Lemma \ref{lem:widthConv}, it suffices to assume that $\mathcal{C}=\mathcal{O}^n$.\\
    Let $\Lambda=\operatorname{span}_{\mathcal{R}}\left\{\mathbf{v}^{(1)},\dots,\mathbf{v}^{(n)}\right\}$ be a basis of vectors realizing the successive minima of $\Lambda$. Define the operator $f(\mathbf{v}^{(i)})=\begin{cases}
        1&i=n\\
        0&\text{else}
    \end{cases}$, which is extended linearly. Then $f\in \Lambda^*$ and moreover, for $\mathbf{u}=\sum_{i=1}^nu_i\mathbf{v}^{(i)}\in \mathcal{O}^n$, we have 
    \begin{equation}\label{eqn:f(u)}
        \left|f(\mathbf{u})\right|=\vert u_n\vert.
    \end{equation}
    Since $\mathbf{u}\in \mathcal{O}^n$, by orthogonality of $\mathbf{v}^{(1)},\dots,\mathbf{v}^{(n)}$ (Theorem \ref{thm:Mink2nd}), for every $i=1,\dots,n$, we have $\vert u_i\vert\leq \frac{1}{\lambda_i(\Lambda)}$. Thus, \eqref{eqn:f(u)} is at most $\frac{1}{\lambda_n(\Lambda)}$. Therefore, $\width(\Lambda)\leq \frac{1}{\lambda_n(\Lambda)}$. 

    On the other hand, for every non-zero $f\in \Lambda^*\setminus\{0\}$, there exists $i=1,\dots,n$, such that $f(\mathbf{v}^{(i)})\neq 0$. Note that $\frac{1}{x^{\log_q\lambda_i(\Lambda)}}\mathbf{v}^{(i)}\in \mathcal{O}^n$, and moreover,
    $$\left|f\left(\frac{1}{x^{\log_q\lambda_i(\Lambda)}}\mathbf{v}^{(i)}\right)\right|=\frac{1}{\lambda_i(\Lambda)}\vert f(\mathbf{v}^{(i)})\vert\geq \frac{1}{\lambda_i(\Lambda)}.$$
    Therefore, $\width(\Lambda)\geq \min_{i=1,\dots,n}\frac{1}{\lambda_i(\Lambda)}=\frac{1}{\lambda_n(\Lambda)}$, so that $\width(\Lambda)=\frac{1}{\lambda_n(\Lambda)}$. 
\end{proof}

In the real setting, it follows from \cite[Lemma 2.1]{KL} that the reciprocal of the first covering minimum is equal to the lattice width. Notice that by combining Theorems \ref{thm:CovMin} and \ref{thm:Width}, we get 
\[\frac{1}{\mu_1(\Lambda, \mathcal{C})}=q\cdot \width_\Lambda(\mathcal C).\]
The factor of $q$ here arises from the discrete nature of the scaling factors in the function field setting, since taking suprema over strict inequalities cannot be translated into a non-strict inequality.

\section{Flatness constant}\label{sec:Flat}

In the classical setting, the covering radius can be dually defined as the supremum over all possible scalings of a convex body such that it admits a lattice-free translate. The next lemma represents a function fields analogue of this representation, where the discrepancy of a factor of $q$ comes from the discrete nature of the possible scalings in this setting. The following lemma shows that the property of a convex body admitting a lattice-free translate depends only on it's covering radius, generalizing Lemma 2.6 from \cite{AK}.
\begin{lemma}\label{lem:hollow}
    Let $\mathcal C\subseteq \mathcal{K}_{\infty}^n$ be a convex body and $\Lambda\subseteq \mathcal{K}_{\infty}^n$ a lattice. Then, $\mathcal C$ admits a translate containing no points of the lattice $\Lambda$ if and only if $\operatorname{CovRad}_\mathcal C(\Lambda)\geq q$.
\end{lemma}
\begin{proof}

    Let $h\in \operatorname{GL}_n(\mathcal{K}_{\infty})$ such that $\mathcal{C}=h\mathcal{O}^n$, and notice that $\mathcal{C}$ admits a translate containing no points of $\Lambda$ if and only if there exists a $\mathbf v\in \mathcal{K}_\infty^n$, such that $(\mathbf v+\mathcal{O}^n)\cap h^{-1}\Lambda=\emptyset$. That is, for every $\mathbf{u}\in \mathcal O^n$ and every $\mathbf z\in h^{-1}\Lambda$, $\mathbf v+\mathbf u\neq h^{-1}\mathbf z$. Rearranging and noticing that $\mathcal O^n,\Lambda$ are closed under additive inverses, we see that this is equivalent to $\mathbf v\notin \mathcal O ^n+h^{-1}\Lambda$, that is, $\operatorname{CovRad}(h^{-1}\Lambda)>1$. By the definition of the covering radius and Lemma \ref{lem:convBod}, this is equivalent to $\operatorname{CovRad}_{\mathcal C}(\Lambda)\geq q$.
\end{proof}

With this Lemma, we are ready to show the function field analogue of the Flatness theorem. Notice that this shows both the existence of an upper bound for width of a lattice-free convex body, and explicitly gives the sharp dimension-independent bound.

\begin{proof}[Proof of Theorem \ref{thm:flatness}]
    As Theorem \ref{thm:Covrad} describes $\operatorname{CovRad}_\mathcal{C}(\Lambda)=\frac{1}{q}\lambda_n(\Lambda,\mathcal{C})$, and Theorem \ref{thm:Width} describes $\operatorname{width}_{\Lambda}(\mathcal{C})=\frac{1}{\lambda_n(\Lambda,\mathcal{C})}$, we see that for every convex body it holds that 
    \[\operatorname{CovRad}_\mathcal{C}(\Lambda)\width_\Lambda(\mathcal{C})=\frac{1}{q}.\]
    Therefore, $\operatorname{CovRad}_\mathcal{C}(\Lambda)\geq q$ is equivalent to $\operatorname{width}_\Lambda(\mathcal{C})\leq \frac{1}{q^2}$. By Lemma \ref{lem:hollow}, this implies that $\mathcal{C}$ admits a $\Lambda$-free translate if and only if $\width_\Lambda(\mathcal{C})\leq \frac{1}{q^2}$.
\end{proof}

\section{Packing Minima}\label{sec:Pack}
We first show that it suffices to assume that $\mathcal{C}=\mathcal{O}^n$.
\begin{lemma}\label{lem:packConv}
    Let $\mathcal{C}=h\mathcal{O}^n$, where $h\in \operatorname{GL}_n(\mathcal{K}_{\infty})$, and let $\Lambda\subseteq\mathcal{K}_{\infty}$. Then for every $i=1,\dots,n$, we have $\rho_i(\Lambda, \mathcal{C})=\rho_i(h^{-1}\Lambda,\mathcal{O}^n)$.
\end{lemma}
\begin{proof}
    Note that 
    $$\rho_i(\Lambda, h\mathcal{O}^n)=\inf\left\{\rho>0:\left(x^{\log_q\rho}h\mathcal{O}^n+L\right)\cap \Lambda\neq L\cap \Lambda,\,\,\,\forall L\in \mathcal{G}(\mathcal{K}_{\infty}^n,n-i)\right\}$$
    $$=\inf\left\{\rho>0:\left(x^{\log_q\rho}\mathcal{O}^n+h^{-1}L\right)\cap h^{-1}\Lambda\neq h^{-1}L\cap h^{-1}\Lambda,\,\,\,\forall L\in \mathcal{G}(\mathcal{K}_{\infty}^n,n-i)\right\}=\rho_i(h^{-1}\Lambda,\mathcal{O}^n).$$
\end{proof}
Motivated by Lemma \ref{lem:packConv}, we denote $\rho_i(\Lambda)=\rho_i(\mathcal{O}^n,\Lambda)$.
\begin{lemma}\label{lem:packSLn(O)inv}
    For every $i=1,\dots,n$, the operator $\rho_i(\Lambda)$ is $\operatorname{SL}_n(\mathcal{O})$ invariant.
\end{lemma}
\begin{proof}
    Let $u\in \operatorname{SL}_n(\mathcal{O})$. Then,
    $$\rho_i(u\Lambda)=\inf\left\{\rho>0:\left(x^{\log_q\rho}\mathcal{O}^n+L\right)\cap u\Lambda\neq L\cap u\Lambda,\,\,\,\forall L\in \mathcal{G}(\mathcal{K}_{\infty}^n,n-i)\right\}$$
    $$=\inf\left\{\rho>0:\left(x^{\log_q\rho}\mathcal{O}^n+u^{-1}L\right)\cap \Lambda\neq u^{-1}L\cap \Lambda,\,\,\,\forall L\in \mathcal{G}(\mathcal{K}_{\infty}^n,n-i)\right\}=\rho_i(\Lambda).$$
\end{proof}
\begin{lemma}\label{lem:rhoMon}
    For every lattice $\Lambda\subseteq \mathcal{K}_{\infty}^n$, we have 
    $$\lambda_1(\Lambda)=\rho_n(\Lambda)\geq \cdots \geq \rho_1(\Lambda).$$
\end{lemma}
\begin{proof}
    Since $\{0\}$ is the only $0$ dimensional linear subspace, we have $$\rho_n(\Lambda)=\inf\left\{\rho>0:\left(x^{\log_q\rho}\mathcal{O}^n+\{0\}\right)\cap \Lambda\neq \{0\}\cap \Lambda=\{0\}\right\}=\lambda_1(\Lambda).$$
    Note that if $(x^{\log_q\rho}\mathcal{O}^n+L)\cap \Lambda\neq 0$ for every $n-i$ dimensional subspace, then the same holds for every $n-i-1$ dimensional subspace, and therefore $\rho_{i-1}(\Lambda)\geq \rho_i(\Lambda)$ for every $i=1,\dots,n$.
\end{proof}
\begin{proof}[Proof of Theorem \ref{prop:PackMin}]
    By Lemma \ref{lem:packConv}, it suffices to assume that $\mathcal{C}=\mathcal{O}^n$. Due to Lemma \ref{lem:rhoMon}, it suffices to prove that $\rho_i(\Lambda)\geq \lambda_1(\Lambda)$ for every $i=1,\dots,n$. For a lattice $\Lambda\subseteq \mathcal{K}_{\infty}^n$, define $$\tau_i(\Lambda)=\sup\left\{\rho>0:\left(x^{\log_q\rho}\mathcal{O}^n+L\right)\cap \Lambda=L\cap \Lambda,\,\,\, \text{ for some }L\in \mathcal{G}(\mathcal{K}_{\infty}^n,n-i)\right\},$$
    so that $\tau_i(\Lambda)=\frac{1}{q}\rho_i(\Lambda)$. By Theorem \ref{them:ughDec} and Lemma \ref{lem:packSLn(O)inv}, it suffices to compute $\rho_i(\Lambda)$ for $\Lambda=\operatorname{span}_{\mathcal{R}}\left\{x^{\log_q\lambda_1(\Lambda)}\mathbf{e}_1,\dots,x^{\log_q\lambda_n(\Lambda)}\mathbf{e}_n\right\}$. Let $L=\operatorname{span}_{\mathcal{K}_{\infty}}\{x^{\log_q\lambda_{i+1}(\Lambda)}\mathbf{e}_{i+1},\dots,x^{\log_q\lambda_{n}(\Lambda)}\mathbf{e}_n\}$. We show that if $\mathbf{u}\in (L+x^{\log_q\rho}\mathcal{O}^n)\cap \Lambda$, for some $\rho\leq \frac{1}{q}\lambda_1(\Lambda)$, then $\mathbf{u}\in L$. Since $\mathbf{u}\in L+x^{\log_q\rho}\mathcal{O}^n$, there exist $\alpha_{i+1},\dots,\alpha_{n}\in \mathcal{K}_{\infty}$ and $o_1,\dots,o_n$ such that \begin{equation}\label{eqn:o_jCond}\left\Vert\sum_{j=1}^no_jx^{\log_q\lambda_j(\Lambda)}\mathbf{e}_j\right\Vert\leq \rho\end{equation} and
    \begin{equation}\begin{split}
        \mathbf{u}=\sum_{j=i+1}^n\alpha_jx^{\log_q\lambda_j(\Lambda)}\mathbf{e}_j+\sum_{j=1}^no_jx^{\log_q\lambda_j(\Lambda)}\mathbf{e}_j\\
        =\sum_{j=1}^io_jx^{\log_q\lambda_j(\Lambda)}\mathbf{e}_j+\sum_{j=i+1}^n(\alpha_j+o_j)x^{\log_q\lambda_j(\Lambda)}\mathbf{e}_j.\end{split}
    \end{equation}
    Since $\mathbf{u}\in \Lambda$, then for every $j=1,\dots,i$, we have $o_j\in \mathcal{R}$ and for every $j=i+1,\dots,n$, we have $\alpha_j+o_j\in \mathcal{R}$. Observe that \eqref{eqn:o_jCond} implies that $\vert o_j\vert\leq \frac{\rho}{\lambda_j(\Lambda)}$ for every $j=1,\dots,n$. Note that since $\rho\leq \frac{1}{q}\lambda_1(\Lambda)$, then $\vert o_j\vert\leq \frac{1}{q}\frac{\lambda_1(\Lambda)}{\lambda_j(\Lambda)}\leq \frac{1}{q}$ for every $j=1,\dots,n$. Therefore, $o_j\in \mathcal{R}$ for $j=1,\dots,i$ implies that $o_j=0$. As a consequence, $\mathbf{u}=\sum_{j=i+1}^n(\alpha_j+o_j)x^{\log_q\lambda_j(\Lambda)}\mathbf{e}_j$, so that $\mathbf{u}\in L$, and therefore $\tau_i(\Lambda)\geq \frac{1}{q}\lambda_1(\Lambda)$. Thus, $\rho_i(\Lambda)\geq \lambda_1(\Lambda)$ for every $i=1,\dots,n$.
\end{proof}
\bibliography{Ref}
\bibliographystyle{amsalpha}
\end{document}